\documentclass[11pt,oneside]{amsart}
\usepackage{amssymb,amsmath,amsthm,amscd,latexsym,indentfirst,verbatim,enumerate,float,geometry,color,graphicx}
\usepackage{array,booktabs,longtable,tikz}

\usepackage[OT2,OT1]{fontenc}

\usepackage{fourier}

\usepackage[backend=bibtex,
    sorting=anyt,
    isbn=false,
    url=false,
    doi=false,
    maxbibnames=100
    ]{biblatex}
\usepackage[all]{xy}

\newcommand{\lbincomb}[5]{\ensuremath{
\vcenter{\hbox{\xymatrix@R=.4pc@C=.2pc{ 
			#3\ar@{-}[dr] &&#4\ar@{-}[dl] &\\
			&*+[o][F-]{#2}\ar@{-}[dr]&&#5\ar@{-}[dl]\\
			&&*+[o][F-]{#1}\ar@{-}[d]&\\
			&&*{}&
}}}}}
	
\newcommand{\rbincomb}[5]{\ensuremath{
\vcenter{\hbox{\xymatrix@R=.4pc@C=.2pc{ 
			 &#4\ar@{-}[dr] &&#5\ar@{-}[dl] \\
			#3\ar@{-}[dr]&&*+[o][F-]{#2}\ar@{-}[dl]\\
			&*+[o][F-]{#1}\ar@{-}[d]&&\\
			&*{}&&
}}}}}

\newcommand{\binfork}[7]{\!\!\!\ensuremath{
\vcenter{\hbox{\xymatrix@R=.4pc@C=.2pc{ 
			#4\ar@{-}[dr] && #5\ar@{-}[dl]\,\,#6\ar@{-}[dr]&&#7\ar@{-}[dl]\\
			&*+[o][F-]{#2}\ar@{-}[dr] &   &*+[o][F-]{#3}\ar@{-}[dl]\\
			&&*+[o][F-]{#1}\ar@{-}[d]&&\\
			&&*{}&&
		}}}}\!\!\!\!}

\newcommand{\rrbincomb}[7]{\ensuremath{
\vcenter{\hbox{\xymatrix@R=.4pc@C=.2pc{ 
			&&#6\ar@{-}[dr] && #7\ar@{-}[dl]\\
			&#5\ar@{-}[dr]& & *+[o][F-]{#3}\ar@{-}[dl]&\\
			#4\ar@{-}[dr] &   &*+[o][F-]{#2}\ar@{-}[dl]&&\\
			&*+[o][F-]{#1}\ar@{-}[d]&&&\\
			&*{}&&&&
}}}}\!\!\!\!\!\!\!\!\!\!}

\newcommand{\ptree}[6]{%
\begin{tikzpicture}[x=5mm,y=6mm,
  every node/.style={inner sep=1pt}]
  \node (v) at (0,0) {$v$};
  \node (L) at (-1.55,1.15) {$#1$};
  \node (R) at ( 1.55,1.15) {$#2$};
  \node (LL) at (-2.55,2.35) {$#3$};
  \node (LR) at (-.85,2.35) {$#4$};
  \node (RL) at ( .85,2.35) {$#5$};
  \node (RR) at ( 2.55,2.35) {$#6$};
  \draw (v)--(L) (v)--(R)
        (L)--(LL) (L)--(LR)
        (R)--(RL) (R)--(RR);
\end{tikzpicture}%
}

\DeclareMathOperator{\End}{End}
\DeclareMathOperator{\Hom}{Hom}

\DeclareMathOperator{\Com}{\mathsf{Com}}
\DeclareMathOperator{\JJord}{\mathsf{JJord}}
\DeclareMathOperator{\AntiCom}{\mathsf{AntiCom}}
\DeclareMathOperator{\ComMag}{\mathsf{ComMag}}
\DeclareMathOperator{\Nov}{\mathsf{Nov}}
\DeclareMathOperator{\Lie}{\mathsf{Lie}}
\DeclareMathOperator{\Ass}{\mathsf{Ass}}
\DeclareMathOperator{\Perm}{\mathsf{Perm}}
\DeclareMathOperator{\PreLie}{\mathsf{PreLie}}
\DeclareMathOperator{\LieAdm}{\mathsf{LieAdm}}

\def\vecotimes{\mathbin{\vec{\otimes}}}

\newcommand\cyrillic[1]{
	{\fontencoding{OT2}\fontfamily{wncyr}\selectfont #1}
		}

\newcommand\mathcyr[1]{\text{\cyrillic{#1}}}
\newcommand\Sha{\textnormal{\mathcyr{Sh}}} 

\DeclareMathAlphabet{\pazocal}{OMS}{zplm}{m}{n}

\def\calO{\pazocal{O}}
\def\calP{\pazocal{P}}
\def\calQ{\pazocal{Q}}

\def\calT{\pazocal{T}}

\DeclareSymbolFont{symbolsC}{U}{pxsyc}{m}{n}
\SetSymbolFont{symbolsC}{bold}{U}{pxsyc}{bx}{n}
\DeclareFontSubstitution{U}{pxsyc}{m}{n}

\DeclareMathSymbol{\medcirc}{\mathbin}{symbolsC}{7}
\DeclareMathSymbol{\medbullet}{\mathbin}{symbolsC}{8}

\DeclareMathAlphabet{\mathbbold}{U}{bbold}{m}{n}

\def\k{\mathbbold{k}}

\newtheorem{lemma}{Lemma}
\newtheorem{proposition}{Proposition}

\newtheorem{theorem}{Theorem}
\newtheorem{example}{Example}

\newcommand{\PP}{\mathbb P}
\newcommand{\Gr}{\operatorname{Gr}}
\newcommand{\sgn}{\mathrm{sgn}}

\newcommand{\triv}{\mathbbold 1}

\title{Are Manin white products of quadratic operads quadratic?}

\author{Vladimir Dotsenko}

\address{Institute of Mathematics, Academy of Mathematics and Systems Science, Chinese Academy of Sciences, Beijing, 100190, China}
\address{Institut de Recherche Math\'ematique Avanc\'ee, UMR 7501, Universit\'e de Strasbourg et CNRS, 7 rue Ren\'e-Descartes, 67000 Strasbourg, France}

\email{vdotsenko@unistra.fr}

\author{Vsevolod Gubarev}
\address{Sobolev Institute of Mathematics, Acad. Koptyug ave. 4, Novosibirsk, Russia}
\address{Novosibirsk State University, Pirogova str. 1, 630090 Novosibirsk, Russia}
\email{wsewolod89@gmail.com}

\author{Pavel Kolesnikov}
\address{Sobolev Institute of Mathematics, Acad. Koptyug ave. 4, Novosibirsk, Russia}
\email{pavelsk77@yandex.ru}

\begin{document}

\begin{abstract}
It is a common belief among experts in operad theory, which is reinforced by the most authoritative references in the domain, that there exist two closely related products of operads, the Hadamard product and the Manin white product, and that whenever the Hadamard product is generated by its binary operations, it coincides with the Manin white product. In fact, there is an intermediate product, which we propose to call the Segre product of operads, which always embeds in the Hadamard product and receives a surjective map from the Manin product; its relationship with both of them is the focus of the paper. 
We give examples showing that the canonical map from the Manin white product to the Hadamard product can fail to be an isomorphism in  essentially different ways, and establish a criterion for the Hadamard product with a given operad to always coincide with the Manin product; this criterion requires one to verify conditions in arities three and four. We also classify all operads with one binary generator to which our Hadamard-to-Manin criterion applies. 
\end{abstract}

\maketitle

\section{Introduction}

In operad theory, there are two important operations on operads, the \emph{Hadamard product} $\calO\otimes\calQ$ that is defined for any operads $\calO$ and $\calQ$ and the \emph{Manin white product} $\calO\medcirc\calQ$ that is defined for quadratic operads $\calO$ and $\calQ$ generated by operations of the same arity (which we shall for simplicity choose to be binary). It is stated in most standard references such as the foundational article of Ginzburg and Kapranov \cite{MR1301191} or the comprehensive monograph of Loday and Vallette~\cite{MR2954392} that these two products are, in general, different but there is an injective map $\calO\medcirc\calQ\hookrightarrow \calO\otimes\calQ$. The goal of this paper is to explain that the canonical map from the Manin white product to the Hadamard product need not be injective, but rather factorizes as a composite of an injective map and a surjective one as
 \[
 \calO\medcirc\calQ\twoheadrightarrow \calO\medcirc_S\calQ\hookrightarrow \calO\otimes\calQ,	
 \] 
where the operad $\calO\medcirc_S\calQ$ in the middle, defined as the suboperad of $\calO\otimes\calQ$ generated by $\calO(2)\otimes\calQ(2)$, is often mistakenly conflated with the Manin white product; by analogy with quadratic algebras, we propose to call it the \emph{Segre product} of $\calO$ and $\calQ$.  

\subsection{Hadamard product}
Operads encode varieties of algebras defined by multilinear identities. For two operads $\calO$ and $\calQ$, it is not unreasonable to study algebras that are tensor products of an $\calO$-algebra and a $\calQ$-algebra. Universal operations that one can define on such algebras are described by the so-called Hadamard product $\calO\otimes\calQ$; we have $(\calO\otimes\calQ)(n)=\calO(n)\otimes\calQ(n)$. However, it is not so easy to describe this operad by generators and relations, and therefore varieties of algebras obtained by the tensor product construction have not been systematically studied by experts in PI-theory, except for sporadic papers on various particular aspects of this construction, such as the work of Gardner, Osborn, and Shestakov \cite{MR1218359}. Note that when considering tensor products of two associative algebras, it is customary to consider such tensor product as an associative algebra with the operation 
 \[
 (a\otimes b)\vdash(a'\otimes b')=(aa')\otimes(bb').	
 \]
Meanwhile, the operation $(a\otimes b)\dashv(a'\otimes b')=(aa')\otimes(b'b)$ is equally legitimate, so the space of universal binary operations on the tensor product of two associative algebras is four-dimensional.

\subsection{Segre product and Manin products}
The first layer of complexity in studying the Hadamard product comes from the fact that even if $\calO$ and $\calQ$ are generated by binary operations only, the same is not necessarily true for $\calO\otimes\calQ$. The simplest possible remedy to this problem is to consider the suboperad of $\calO\otimes\calQ$ generated by $\calO(2)\otimes\calQ(2)$. This is what was first proposed by Ginzburg and Kapranov \cite[Sec.~2.2]{MR1301191}, who claimed that this suboperad, which they denoted $\calO\medcirc\calQ$, is an analogue for operads of a construction considered by Manin \cite{MR927397} for quadratic algebras. Algebras with quadratic relations, or simply quadratic algebras \cite{MR2177131}, are omnipresent in mathematics. There are many operations that allow one to construct new quadratic algebras from existing ones, from the simplest ones such as the tensor product $A\otimes B$, the connected sum $A\oplus B$, and the coproduct $A\coprod B$ (also known as free product), to more complex ones such as the Segre product $A\medcirc B$ and the Veronese powers, motivated by suitable constructions from algebraic geometry \cite{MR2177131}. In the 1980s, Manin \cite{MR927397} realized that there exists another very important operation $A\medbullet B$ that is related to the Segre product via the Koszul duality theory for quadratic algebras: $A \medbullet B=(A^!\medcirc B^!)^!$. The operations $A\medcirc B$ and $A\medbullet B$ together possess various remarkable compatibility properties; nowadays it is common to consider these structures together and call them, respectively, Manin white product and Manin black product. Unlike the simplest monoidal structures on quadratic algebras mentioned above which are generated by direct sums of the vector spaces of generators of factors, Manin products are generated by tensor products of the vector spaces of generators of factors. Some of their properties were axiomatized under the name ``quadratic categories'' by Tsemo and Woungang \cite{MR2337188}, who however do not include as an axiom the interchange law between the operations. An axiomatization called a ``$2$-monoidal category'' that includes the interchange law is due to Vallette \cite{MR2427978}. 

For operads, quadraticity means that every relation between the generating operations is a combination of terms built of two generating operations; thus, if all generating operations are binary, a quadratic relation has three arguments. Ginzburg and Kapranov 
stated in \cite[Prop.~2.2.4]{MR1301191} that for operads $\calO$ and $\calQ$ generated by binary operations subject to quadratic relations, the operad $\calO\medcirc\calQ$ is of the same kind, giving an explicit set of relations of that operad. In fact, the original presentation of that operad in the published version of their paper contained a slight inaccuracy that was promptly fixed in \cite{MR1360619}, and became a blueprint for a subsequent generalization to the case of properads by Vallette \cite{MR2427978}, the presentation in the definitive treatment of algebraic operads by Loday and Vallette \cite{MR2954392}, the very interesting work of Manin and Vallette~\cite{MR4170060} exploring the multiverse of monoidal structures on categories of quadratic data, etc. It is therefore quite reasonable to say that those products have deep intrinsic meaning for operads considered as mathematical objects in their own right.
However, it turns out that, contrary to the claim of \cite[Prop.~2.2.4]{MR1301191}, the suboperad of $\calO\otimes\calQ$ generated by $\calO(2)\otimes\calQ(2)$ is not generally defined by quadratic relations only, even if the same is true for $\calO$ and $\calQ$. We shall give some examples of this behaviour below. This phenomenon suggests that this operad should have its own name and notation; motivated by the classical constructions of commutative algebra, we call it the Segre product and denote $\calO\medcirc_{S}\calQ$. In hindsight, it is not terribly surprising: a ``similar'' notion of a Veronese power was previously shown to behave quite badly when computed for quadratic operads \cite[Sec.~3.6]{MR4151721}. Thus, it is crucial to distinguish between the two constructions; we believe that a large proportion of papers in operad theory dealing with Manin products ignore the distinction between the Manin white product and the Segre product, and this is likely to lead to at least partially incorrect claims that need to be fixed.  

\subsection{Outline of the paper}
In this paper, we present new results that will hopefully clarify relationships between the Hadamard product, the Segre product, and the Manin product of operads, with particular emphasis on Segre products. In Section \ref{sec:recoll}, we recall all the relevant definitions and introduce some notation. Most new theoretical results are contained in Section \ref{sec:H-S-M}. We first show that the Segre square of the operad $\Lie$ is the operad $\ComMag$ of commutative magmatic algebras (Theorem \ref{th:HadamardLie}) and give, building upon work of Vallette \cite[Prop.~15]{MR2427978}, a criterion that allows us to determine, for a given binary quadratic operad $\calQ$, whether $\calO\otimes\calQ=\calO\medcirc_{S}\calQ$ for all binary operads $\calO$; it turns out that it reduces to a simple computation involving elements of arity three only. 
Due to the conflation of Segre products with Manin white products, the criterion of Vallette was always perceived as ensuring that $\calO\otimes\calQ\cong\calO\medcirc\calQ$; we present examples that demonstrate that the Segre product $\calO\medcirc_{S}\calQ$ of two binary quadratic operads is not necessarily a quadratic operad. We proceed by establishing a criterion (Theorem \ref{th:IsoCrit}) that allows us to determine, for a given binary quadratic operad $\calQ$, whether 
$\calO\otimes\calQ\cong\calO\medcirc\calQ$ for all binary quadratic operads $\calO$; by contrast with the Hadamard-to-Segre criterion, this criterion additionally imposes conditions in arity four. Finally, in Section \ref{sec:classif}, we classify all operads $\calQ$ with one binary generator to which our Hadamard-to-Manin criterion applies.

\subsection*{Acknowledgements} This research is partially supported by the Program of Fundamental Research RAS, FWNP-2026-0017. We thank Bauyrzhan Sartayev for useful discussions related to Theorem \ref{th:HadamardLie}. 

\subsection*{Conventions} All vector spaces in this paper are defined over a ground field $\k$ of zero characteristic. For simplicity, we work with operads generated by binary operations, though most of our results admit easy generalizations for operads generated by operations of the same arity $m\ge 2$. We fix notation for irreducible $S_3$-modules: we denote the trivial module by $\mathbbold{1}$, the sign module by $\sgn$, and the standard two-dimensional module by $V(2,1)$.

\section{Recollections on binary quadratic operads}\label{sec:recoll}

An operad is an abstraction of the algebraic structure that one can define on the collection $\End_A=\{\Hom(A^{\otimes n},A)\}$ of multilinear operations on a given vector space $A$. Concretely, one can build new multilinear operations from the given ones by substitution of multilinear maps into one another and by the symmetric group action, and axioms of an operad express compatibilities between these. We introduce some basic notation that we use to work with binary quadratic operads; the reader is invited to consult the monograph \cite{MR2954392} for a comprehensive introduction to operad theory.

Suppose $\mathrm{Var} $ is a multilinear variety of binary algebras, i.e., the class of all vector spaces equipped with certain bilinear operations satisfying certain multilinear identities (for example, the classes of Lie, associative, or Poisson algebras). The free algebra $F_{\mathrm {Var}}(X)$ generated by the countable set $X=\{x_1,x_2,\dots \}$ contains a family of subspaces $\mathrm{Var}(n)$ spanned by multilinear monomials of degree $n$ depending on $x_1,x_2,\dots, x_n$. Then the family $(\mathrm{Var}(n))_{n\ge 1}$ has a natural operad structure. A structure of a $\mathrm{Var}$-algebra on a vector space $A$ is given by a morphism of operads $\mathrm{Var} \to \mathrm{End}_A$. We shall use the notation $\mathrm{Var}$ both for the variety of algebras and for the corresponding operad. 

\subsection{Free operads and quadratic data for operads}
Suppose $V$ is a finite-dimensional space equipped with (right) linear action of the symmetric group $S_2$. Denote by $\calT(V)$ the free symmetric operad generated by $V=\calT(V)(2)$, so that in particular 
 \[
\calT(V)(3) = (V\vecotimes V)\otimes_{\Bbbk S_2} \Bbbk S_3,
 \]
where $V\vecotimes V$ is the tensor square of the space $V$ considered as a $\Bbbk S_2$-module
by
 \[
(u\otimes v)^{(12)} = u\otimes v^{(12)},\quad u,v\in V.
 \]
Notation $\vecotimes$ is a useful shorthand for a vector space of ``tree tensors'': its elements should be thought of as decorations of trees with three leaves,
 \[
u\otimes v\leftrightarrow\lbincomb{u}{v}{1}{2}{3} . 	
 \]
For example, let $x$ be a bilinear operation on a $\mathrm{Var}$-algebra $A$ so that $x(a,b) = a*b$ for $a,b\in A$. Then $x^{(12)}(a,b) = b*a$. 
Let $y$ be another operation, $y(a,b)=a\cdot b$. Within these notations,
$x\vecotimes y$ corresponds to a trilinear operation such that 
 \[
(x\vecotimes y)(a,b,c) = x(y(a,b),c) = (a\cdot b)*c,
 \]
for $a,b,c\in A$.
Similarly,
 \[
\begin{gathered}
(x\vecotimes y)^{(13)}(a,b,c) = x(y(c,b),a) = (c\cdot b)*a, \\
(y^{(12)}\vecotimes x)(a,b,c) = y^{(12)}(x(a,b),c) = c\cdot (a* b), \\
(y\vecotimes x^{(12)})(a,b,c) = y(x^{(12)}(a,b),c) = (b* a)\cdot c.
\end{gathered}
 \]
While to write down identities between iterated substitutions of binary operations, it is convenient to use the symmetric group actions, for computations in free operads, it will be preferable for us to choose a basis of ``shuffle tree monomials''. Recall that, in the case of operads generated by binary operations, shuffle trees are particular choices of planar representatives of abstract rooted binary trees whose leaves are labelled by elements of a finite ordered set: we draw such a tree on the plane so that the minimal leaf of the left subtree of any vertex is smaller than the minimal leaf of the right subtree, so that, for example, the shuffle trees with three leaves are precisely
 \[
T_1=\lbincomb{}{}{1}{2}{3},\qquad  T_2=\lbincomb{}{}{1}{3}{2},\qquad T_3=\rbincomb{}{}{1}{2}{3} . 	 	
 \]
We denote by $RC_n$ the only shuffle right comb with $n$ leaves. 

A shuffle tree monomial has an underlying shuffle tree, and a decoration of each vertex of that tree of a basis element of the vector space of binary operations; more generally, we can talk about ``tree tensors'' where we decorate a shuffle tree by any vectors of the vector space of binary operations, and treat these elements as tensors, imposing linearity with respect to the label of each of the vertices. 
It will help to introduce some notation. For a binary shuffle tree $T$ with $n$ leaves, the vector space of $T$-shaped tree tensors in $\calT(V)$ is the tensor product
 \[
\bigotimes_{v\in\mathrm{Vert}(T)}V.	
 \]
If the space of generators $V$ is clear from the context, we denote this vector space $D_T$. For any operad $\calQ=\calT(V)/(R)$, we have the evaluation map
 \[
\epsilon_T\colon D_T\to \calQ(n) 	
 \]
that composes operations along the tree $T$; it is the composition of the obvious embedding $D_T\hookrightarrow\calT(V)(n)$ and the canonical projection $\calT(V)(n)\twoheadrightarrow\calQ(n)$. 

As an example, if $\{e_i\}_{i\in I}$ is a basis of $V$, then the shuffle tree monomials
\begin{equation}\label{eq:shuffle3}
T_1^{i,j}=\lbincomb{e_i}{e_j}{1}{2}{3},\qquad  T_2^{i,j}=\lbincomb{e_i}{e_j}{1}{3}{2},\qquad T_3^{i,j}=\rbincomb{e_i}{e_j}{1}{2}{3}  	 	
\end{equation}
form a basis of $\calT(V)(3)$. See \cite[Ch.~5]{MR3642294} and \cite[Sec.~8.2]{MR2954392} for details on the related combinatorics. 
When $V$ is the one-dimensional trivial $S_2$-module, the operad $\calT(V)$ is usually called the \emph{commutative magmatic operad} and denoted $\ComMag$.

Let $R$ be an $S_3$-submodule of $\calT(V)(3)$. The pair $(V,R)$ is usually referred to as \emph{quadratic data}; one can use it to  define an operad $\calT(V)/(R)$, the quotient of the free operad $\calT(V)$ modulo the ideal generated by $R$.

\begin{example}\label{exmp:com}
Let $V$ be the trivial $S_2$-module with a basis element $\mu$; it encodes a commutative binary operation. We have an $S_3$-module isomorphism $\calT(V)(3)\cong \mathbbold{1}\oplus V(2,1)$,
 and therefore the free operad $\calT(V)$ admits two non-trivial quadratic quotients. The submodule isomorphic to $V(2,1)$ has a basis 
 \[
\mu\vecotimes \mu - (\mu\vecotimes \mu)^{(13)},\quad \mu\vecotimes \mu - (\mu\vecotimes \mu)^{(23)},
 \]
and the corresponding quotient is the operad $\Com$ of associative and commutative algebras. The submodule isomorphic to $\mathbbold{1}$ has a basis 
 \[
\mu\vecotimes \mu + (\mu\vecotimes \mu)^{(13)} + (\mu\vecotimes \mu)^{(23)},
 \]
and the corresponding quotient is the operad of 3-nil commutative nonassociative algebras; it is known under several different names, including mock Lie algebras \cite[Sec.~3.9]{MR1358617}, and Jacobi--Jordan algebras \cite{MR3247244}. We feel that the last name is very descriptive, since the defining identity of this operad is a Jacobi-like identity that implies the Jordan identity, and we suggest to denote this operad $\JJord$.
\end{example}

\begin{example}\label{exmp:anti}
Let $V$ be the sign $S_2$-module with a basis element $\nu$; it encodes an anti-commutative binary operation. We have an $S_3$-module isomorphism $\calT(V)(3)\cong \sgn\oplus V(2,1)$,  
and therefore the free operad $\calT(V)$ admits two non-trivial quadratic quotients. The submodule isomorphic to $\sgn$ has a basis 
 \[
\nu\vecotimes \nu - (\nu\vecotimes \nu)^{(13)} - (\nu\vecotimes \nu)^{(23)},
 \]
and the corresponding quotient is the operad $\Lie$ of Lie algebras. The submodule isomorphic to $V(2,1)$ has a basis 
 \[
\nu\vecotimes \nu + (\nu\vecotimes \nu)^{(13)}, \quad \nu\vecotimes \nu + (\nu\vecotimes \nu)^{(23)} ,
 \]
and the corresponding quotient is the operad $\AntiCom$ of anti-commutative and anti-associative algebras, also called the mock commutative algebras in \cite[Sec.3.9]{MR1358617}. 
\end{example}

\begin{example}\label{exmp:Perm}
Let $V$ be the regular $S_2$-module with basis $e_1=e$ and $e_2=e^{(12)}$, and let $R$ be the $S_3$-submodule of $\calT(V)(3)$ generated by
 \[
 e_1\vecotimes e_1 - (e_2\vecotimes e_2)^{(13)}, \quad e_1\vecotimes e_1 - (e_1\vecotimes e_1)^{(23)}.
 \]
In this case, the operad $\mathcal P(V,R)$ is the operad $\Perm$ of permutative associative algebras introduced by Chapoton \cite{MR1860996}.
\end{example}

\begin{example}\label{exmp:Nov}
Let $V$ be the regular $S_2$-module with basis $e_1=e$ and $e_2=e^{(12)}$, and let $R$ be the $S_3$-submodule of $\calT(V)(3)$ generated by
 \[
\begin{gathered}
e_1\vecotimes e_1 - e_1\vecotimes e_2 -(e_2\vecotimes e_2)^{(13)} + (e_2\vecotimes e_1)^{(23)}, \\
e_1\vecotimes e_1 - (e_1\vecotimes e_1 )^{(23)}.
\end{gathered}
 \]
In this case, the operad $\mathcal P(V,R)$ is the operad $\Nov$ of Novikov algebras, introduced by Gelfand and Dorfman \cite{MR554407} and named by Osborn \cite{MR1163779}.
\end{example}

\subsection{The Hadamard product and the Segre product}

Let $\calO$ and $\calQ$ be two binary operads. As we mentioned in the introduction, one can define the \emph{Hadamard product} $\calO\otimes\calQ$ by the formula $(\calO\otimes\calQ)(n):=\calO(n)\otimes\calQ(n)$ with componentwise composition and symmetric group action.
We define the \emph{Segre product} $\calO\medcirc_S\calQ$  as the suboperad of $\calO\otimes\calQ$ generated by $\calO(2)\otimes\calQ(2)$. 

\begin{example}\leavevmode
\begin{itemize}
\item For every binary operad $\calO$, we have $\calO\medcirc_S\Com=\calO\otimes \Com \cong \calO$ for trivial reasons.
\item For every binary operad $\calO$, it is known that the operad $\calO\otimes\Perm$ is generated by binary operations \cite[Sec.~3]{MR1860996} so $\calO\medcirc_S\Perm=\calO\otimes\Perm$. This operad encodes \emph{$\calO$-dialgebras} \cite{MR1860994, MR2419658, MR4448776}.
\end{itemize}
\end{example}

\subsection{Manin white product}

Let $\calO = \calT(U)/(R)$ and $\calQ=\calT(V)/(S)$ be two binary quadratic operads. Then the vector space $(\calO\medcirc_S\calQ)(3)$ can be described as follows \cite[Sec.~8.8]{MR2954392}. The vector space
$\calT(U\otimes V)(3)$ can be canonically embedded into
$\calT(U)(3)\otimes \calT(V)(3)$ by interchanging tensor factors:
 \[
\Phi\colon (u_1\otimes v_1)\vecotimes(u_2\otimes v_2)\mapsto (u_1\vecotimes u_2)\otimes(v_1\vecotimes v_2).
 \]
Then the kernel of the canonical map $\calT(U\otimes V)(3)\twoheadrightarrow (\calO\medcirc_{S}\calQ)(3)$ 	
is sent by the map $\Phi$ to a subspace of
 \[
R\otimes \calT(V)(3)+\calT(U)(3)\otimes S\subseteq\calT(U)(3)\otimes \calT(V)(3),
 \]
and hence the vector space
 \[
\Phi^{-1}(R\otimes \calT(V)(3)+\calT(U)(3)\otimes S)	
 \] 
consists of all quadratic relations that hold for $U\otimes V$ in $\calO\medcirc_{S}\calQ$. This leads to the definition of the \emph{Manin white product}
 \[
\calO\medcirc \calQ := \calP\left(U\otimes V, \Phi^{-1}(R\otimes \calT(V)(3)+\calT(U)(3)\otimes S)\right).
 \]
By definition, there exist canonical morphisms
 \[
\calO\medcirc \calQ \twoheadrightarrow \calO\medcirc_{S}\calQ\hookrightarrow\calO\otimes\calQ.
 \]
We shall see below that neither of these morphisms has to be an isomorphism.

\section{Hadamard, Segre, and Manin products: examples and general criteria}\label{sec:H-S-M}

In this section, we collect all new theoretical results of this paper. Namely, we present several examples of Segre and Manin products to help the reader develop intuition about them, and establish criteria for isomorphisms of Hadamard and Segre products with the given operad $\calQ$ (in Section \ref{sec:H-S}) and of Hadamard and Manin products with the given operad $\calQ$ (in Section \ref{sec:H-M}) .

\subsection{The Segre square of the Lie operad}

The Lie operad furnishes the simplest example showing that the Segre product of two operads does not have to coincide with their Hadamard product. Indeed, we have
\begin{gather*}
\dim (\Lie\otimes\Lie)(2) =\dim (\Lie(2)\otimes\Lie(2))=1,\\
\dim (\Lie\otimes\Lie)(3) =\dim (\Lie(3)\otimes\Lie(3))=4,
\end{gather*}
so the Segre square of the operad $\Lie$ is generated by a one-dimensional vector space of binary operations, and hence its arity-three component is at most three-dimensional, showing that
 \[
\Lie\medcirc_S\Lie\neq \Lie\otimes\Lie.	
 \]
Let us show that in this case, the Segre product is the free operad $\ComMag$ on one binary commutative generator. This statement is announced in \cite[Ex.~2.13]{bandiera2016}, but it relies on a generally false assumption that the Manin white product always coincides with the Segre product, and therefore requires an additional proof. 

\begin{theorem}\label{th:HadamardLie}
The suboperad of $\Lie\otimes\Lie$ generated by $[-,-]\otimes[-,-]$ is isomorphic to $\ComMag$. Equivalently, the commutative product
$(x\otimes u)\ast(y\otimes v)=[x,y]\otimes[u,v]$ on the tensor product of two Lie algebras satisfies no universal polynomial identities other than the consequences of commutativity.
\end{theorem}

\begin{proof}
It is well known that we have $\dim \ComMag(n) = (2n-3)!!$, moreover, a basis of $\ComMag(n)$ consists of (abstract) rooted binary trees whose leaves are bijectively labelled by $\{1,\ldots,n\}$.
For each rooted binary tree $T$, let us define two planar realizations of it. A choice of a planar realization amounts to choosing, for each internal vertex of $T$, which of its subtrees is the left one and which is the right one. The first realization we choose is the shuffle realization $T_{\Sha}$: the left subtree is the one whose minimal leaf is smaller, and the right subtree is the other one. To define the second realization, which we denote $T_{\Sha}'$, let us call the depth of a vertex of~$T$ its distance from the root (so that the root has depth zero); we call a vertex odd/even if its depth is odd/even. The planar tree $T_{\Sha}'$ is then defined by postulating that for odd vertices the planar order is the shuffle order, and for even vertices it is the opposite one (the left subtree is the one whose minimal leaf is larger, and the right subtree is the other one). As an example, here are these two planar realizations of the same binary tree: 
\begin{equation}\label{eq:balanced-two-emb}
T_{\Sha}=\lbincomb{}{}{1}{2}{3} ,\qquad 	
T_{\Sha}'=\rbincomb{}{}{3}{2}{1} .	
\end{equation}
For a planar realization $\alpha$ of a binary tree $T$, we denote by $b_\alpha\in\Lie(n)$ the iterated
commutator obtained by replacing every leaf labelled~$i$ with $a_i$ and every internal vertex with the Lie bracket; the order of arguments of the bracket corresponds to the planar order. We may use this formula to define an element $b_\alpha\otimes b_\alpha\in \Lie(n)\otimes \Lie(n)$. Note that changing the planar order of two children of an internal vertex of $T$ changes the sign of $b_\alpha$ and hence leaves
$b_\alpha\otimes b_\alpha$ unchanged. It follows that the element $b_\alpha\otimes b_\alpha$ only depends on the tree $T$ and not on its planar realization, and we may define $\Phi_n(T):=b_\alpha\otimes b_\alpha$. Extending this map linearly gives us a well-defined map
 \[
\Phi_n\colon \ComMag(n)\to\Lie(n)\otimes\Lie(n).
 \]

For a fixed planar realization $\alpha$ of a rooted binary tree $T$ with $n$ leaves, let us expand the element $b_\alpha\in\Lie(n)$ inside $\Ass(n)$ using the standard embedding of operads $\Lie\subset\Ass$ that sends the Lie bracket to $a_1a_2-a_2a_1$. Clearly, such expansion is the sum over all possible choices of one of the two orders of the child subtrees of every internal vertex of $T$. Consequently, a word
$w_\sigma=a_{\sigma(1)}\ldots a_{\sigma(n)}$
occurs if and only if the leaf set of every rooted subtree of~$T$ occupies consecutive positions in the word
$\sigma(1)\ldots\sigma(n)$.
Indeed, the order of the two child subtrees at every internal vertex is then uniquely determined by $\sigma$, so exactly
one choice in the commutator expansion produces $w_\sigma$.
The coefficient is $(-1)^{r_T(\sigma)}$, where $r_T(\sigma)$ denotes the number of internal vertices at which the order
of the two child subtrees is reversed.

As an example, for the shuffle rooted binary tree 
 \[
\binfork{}{}{}{1}{2}{3}{4} 	,
 \]
the corresponding Lie monomial is $[[a_1,a_2],[a_3,a_4]]$. Expanding both commutators gives
$$
b_T=a_1a_2a_3a_4-a_1a_2a_4a_3
-a_2a_1a_3a_4+a_2a_1a_4a_3
-a_3a_4a_1a_2+a_3a_4a_2a_1
+a_4a_3a_1a_2-a_4a_3a_2a_1.
$$
For $w_\sigma=a_3a_4a_2a_1$, the orders of the two children are reversed at the root and at the vertex with leaves $1,2$.
Thus, $r_T(\sigma)=2$, and the coefficient equals $(-1)^2=1$.
On the other hand, $a_1a_3a_2a_4$ does not occur, since the letters $a_1,a_2$ belonging to the same rooted subtree are separated by $a_3$.

Let us prove that every common interval of $\sigma_{T_{\Sha}}$ and $\sigma_{T_{\Sha}'}$ is the leaf set of some rooted subtree of~$T$.
Let $I$ be a nonempty common interval of $\sigma_{T_{\Sha}}$ and $\sigma_{T_{\Sha}'}$, and let $v$ be the vertex of maximal depth whose subtree
contains all leaves of~$I$. If $v$~is a~leaf, we are done.
Otherwise, let us denote by $A$ and $B$ the leaf sets of the two children of $v$; by maximality of depth of $v$, $I$ has nonempty intersection with both $A$ and $B$; our assertion will be proved if we show that $I\cap A=A$ and $I\cap B=B$. Without loss of generality, we may assume that $A$~precedes~$B$ in $\sigma_{T_{\Sha}}$.

Suppose first that the vertex $v$~is odd. Then $A$~precedes~$B$ in $\sigma_{T_{\Sha}'}$. Thus, the small neighbourhoods of the vertex $v$ in the two planar trees look as follows (where vertices other than $v$ shown in the figure are labelled by the subsets of their leaves): 
\begin{center}
\begingroup
\begin{tabular}{@{}c@{\hspace{5mm}}c@{}}
$T_{\Sha}$ & $T_{\Sha}'$ \\[2pt]
\ptree{A}{B}{A_1}{A_2}{B_1}{B_2} &
\ptree{A}{B}{A_2}{A_1}{B_2}{B_1} 
\end{tabular} 
\endgroup
\end{center}
Since $I$ occupies consecutive positions in both permutations, it is clear that $I\cap A$ is a suffix of both orders restricted to~$A$, while $I\cap B$ is a~prefix of both orders restricted to~$B$. 
Every internal child of~$v$ is even, so its two child blocks occur in opposite orders. 
No nonempty proper subset can be a common prefix or a common suffix of such orders.
Hence, $I\cap A=A$ and $I\cap B=B$, as required.

Suppose now that the vertex $v$~is even. Then the order of $A$ and $B$ is reversed between $\sigma_{T_{\Sha}}$ and $\sigma_{T_{\Sha}'}$. Thus, the small neighbourhoods of the vertex $v$ in the two planar trees look as follows (where vertices other than $v$ shown in the figure are labelled by the subsets of their leaves): 
\begin{center}
\begingroup
\begin{tabular}{@{}c@{\hspace{5mm}}c@{}}
$T_{\Sha}$ & $T_{\Sha}'$ \\[2pt]
\ptree{A}{B}{A_1}{A_2}{B_1}{B_2} &
\ptree{B}{A}{B_1}{B_2}{A_1}{A_2} 
\end{tabular} 
\endgroup
\end{center}
Since $I$ occupies consecutive positions in both permutations, it is clear that $I\cap A$ is a~suffix of $\sigma_{T_{\Sha}}|_A$ and a~prefix of $\sigma_{T_{\Sha}'}|_A$, while $I\cap B$ is a~prefix of $\sigma_{T_{\Sha}}|_B$ and a~suffix of $\sigma_{T_{\Sha}'}|_B$.
Every internal child of~$v$ is odd, so its two child blocks occur in the same order.
No nonempty proper subset can be a~prefix of one such order and a~suffix of the other.
Hence $I\cap A=A$ and $I\cap B=B$, as required.

We note that a rooted binary tree can be uniquely reconstructed from the sets of leaves of all its rooted subtrees.
Indeed, among such sets, there is just one pair $I,I'$ with $I\sqcup I'=\{1,\ldots,n\}$, which are the sets of leaves of two subtrees of the root, and then one may continue reconstruction by induction.

The coefficient of $w_{\sigma_{T_{\Sha}}}\otimes w_{\sigma_{T_{\Sha}'}}$ in $\Phi_n(T)$ is $\pm1$.
For every other binary tree $U$, the coefficient is zero, since otherwise every leaf set of a subtree of~$U$
would be a common interval of $\sigma_{T_{\Sha}}$ and $\sigma_{T_{\Sha}'}$, forcing $U=T$.
Thus the images of distinct binary trees are linearly independent, and $\Phi_n$ is injective for every $n\geq1$.
\end{proof}

\subsection{Condition for Hadamard-to-Segre isomorphisms}\label{sec:H-S}

In this section, we give an easily verifiable criterion for the Hadamard product with the operad $\calQ$ to be ``well behaved'', so that $\calO\otimes\calQ=\calO\medcirc_{S}\calQ$ for all binary operads $\calO$. This is related to the criterion of Vallette \cite[Prop.~15]{MR2427978} and its version of Strohmayer \cite[Prop.~1.26]{MR2440264}, yet, neither of those two references distinguish between Segre products and Manin products, so we opt for producing a proof from scratch. 

\begin{proposition}\label{prop:ValletteCond}
For a binary quadratic operad $\calQ$, we have equalities
 \[
\calO\otimes\calQ=\calO\medcirc_{S}\calQ	
 \]
for all binary quadratic operads $\calO$ if and only if 
 \[
\tag{RComb3} \text{the map} \quad \epsilon_{RC_3}\colon D_{RC_3}\to \calQ(3)\quad \text{is surjective}. 	
 \]
\end{proposition}

\begin{proof}
To prove the necessity, it is enough to consider $\calO=\ComMag$. Indeed, to obtain all elements of the component $(\ComMag\otimes\calQ)(3)=\ComMag(3)\otimes\calQ(3)$ by compositions of binary operations, we should be able to write it as an element in the image of $\epsilon_S$ for any three-leaf shuffle tree $S$ (these trees form a basis of $\ComMag$). Since all such trees are in the same $S_3$-orbit, it is enough to check our condition for $S=RC_3$. To prove that our condition is sufficient, it is enough to deduce from it that for every binary shuffle tree $T$ the map $\epsilon_T$ is surjective; this will manifestly allow us to write any element of $\calO\otimes\calQ$ as a composition of binary operations. We already know that the map $\epsilon_T$ is surjective for $T=RC_3$, and $S_3$-equivariance implies that it is surjective for every binary shuffle tree with three leaves. Note that the operad $\Com$ is one-dimensional in each arity, and for each binary shuffle tree $T$ with $n-1$ vertices, that tree, viewed as an element of $\Com(n)$, forms a basis of $\Com(n)$; moreover, every binary shuffle tree $T'$ with $n-1$ vertices, viewed as an element of $\Com(n)$, is equal to $T$. Writing a proof of this equality as a consequence of quadratic relations of $\Com$ (which say that all three shuffle trees with $2$ vertices are equal to one another), and replacing, at each step, an equality $U=U'$ of two shuffle trees with three leaves by an expression of $\epsilon_U(\alpha\otimes\beta)$ as a linear combination of elements of the form $\epsilon_{U'}(\alpha'\otimes\beta')$, we show that every element in the image of $\epsilon_{T'}$ belongs to the image of $\epsilon_T$, proving the required surjectivity.
\end{proof}

\subsection{The Segre product with the Novikov operad}

One important instance where the Segre product turns out to be exactly the right notion to consider arises in work of the third-named author with Orazgaliev and Sartayev \cite{MR3995778} and concerns the so called derived identities. 

For a binary operad $\calO$, let us consider the operad $\calO\mathrm{Der}$ encoding $\calO$-algebras equipped with a derivation $\partial$. For every generating operation $x\in\calO(2)$, we may consider the two operations $x^\prec (a_1,a_2) = x(a_1,\partial(a_2))$
and $x^\succ (a_1,a_2) = x(\partial(a_1),a_2)$ in $\calO\mathrm{Der}(2)$. It is established in \cite[Cor.~3]{MR3995778} that the suboperad of $\calO\mathrm{Der}$ generated by all these operations coincides with the Segre product $\calO\medcirc_S\Nov$.

The third-named author and Sartayev proved in \cite[Sec.~5]{MR4589276} that every algebra satisfying the arity-three identities of the binary operations of $\Ass\otimes\Nov$ can be embedded into a suitable associative algebra equipped with a derivation; this implies that the Segre product $\Ass\medcirc_S\Nov$ is a quadratic operad. However, it was established by Dauletiyarova and Sartayev \cite{DS25} that every $\Nov\medcirc_S\Nov$-algebra satisfies the identity
\[
(a \succ (b \prec c)) \prec d + (a \succ (b \prec d)) \prec c = a \succ ((b \prec c) \prec d) + ((a \succ b) \prec c) \prec d
\]
which is not a corollary of the quadratic relations satisfied by these operations. Hence, the Segre product $\Nov\medcirc_S\Nov$ is not quadratic. A necessary and sufficient condition for the Segre product $\calO\medcirc_S\Nov$ to coincide with the Hadamard product $\calO\otimes\Nov$ was recently established by the third-named author and Sartayev \cite[Th.~1, Prop.~3]{KS26}: for a binary quadratic operad $\calO$, this happens if and only if the operad $\calO$ defines a $2$-variety of algebras (that is, the product of two ideals in any $\calO$-algebra is again an ideal), see \cite{MR401849}. Thus, conditions for the Manin product to coincide with the Hadamard product may occasionally recover classical notions of ring theory.  

\subsection{The Manin square of the operad \texorpdfstring{$\AntiCom$}{AntiCom}}

It has been a general belief in the theory of Manin products of operads that bizarre phenomena may only emerge when $\calO\otimes\calQ\neq \calO\medcirc_S\calQ$. Celebrated operads $\calQ$ for which 
 \[
 \calO\otimes\calQ=\calO\medcirc_S\calQ\cong \calO\medcirc\calQ	
 \]
for every binary quadratic operad $\calO$ include $\Com$, $\Perm$, the operad of two strongly compatible commutative products $\Com_2$ defined in \cite{MR2333979}, the operad $\mathsf{ComTriAs}$ defined in \cite{MR2277706} etc. Let us show that in general, the condition $\calO\otimes\calQ=\calO\medcirc_S\calQ$ does not imply that these two products are isomorphic to the Manin product $\calO\medcirc\calQ$. 

\begin{proposition}\label{prop:AntiCom}
We have $\AntiCom\otimes\AntiCom=\AntiCom\medcirc_S\AntiCom$. The canonical morphism 
 \[
\AntiCom\medcirc\AntiCom\twoheadrightarrow\AntiCom\medcirc_{S}\AntiCom 	
 \]
is not an isomorphism. 
\end{proposition}

\begin{proof}
For the first assertion, we note that 
\begin{gather*}
\dim \AntiCom(n)=1 \text{ for }1\le n\le 3,\\
\dim \AntiCom(n)=0 \text{ for }n\ge 4,
\end{gather*}
so the criterion of Proposition \ref{prop:ValletteCond} applies for rather trivial reasons.

Let us now compute all quadratic relations that hold for the binary generator $\mu=\nu\otimes\nu $ in $\AntiCom \otimes \AntiCom$. Note that this generator is symmetric, and there are just four possibilities for an $S_3$-submodule of the arity three component of the free operad on one binary symmetric generator $\ComMag(3)$. Since we have $\dim\AntiCom(3)\otimes \AntiCom(3)=1$, the $S_3$-module of relations is two-dimensional, and the quadratic relations are the associativity relations for $\mu$. Thus, we have
 \[
\AntiCom\medcirc\AntiCom\cong \Com. 	
 \]
However, we have $\AntiCom(4)=0$, implying $(\AntiCom\medcirc_S\AntiCom)(4)=0$, forcing the canonical surjection from the Manin product to the Hadamard product to have a nontrivial kernel. 
\end{proof}

\subsection{Hadamard product with \texorpdfstring{$\ComMag$}{ComMag}}

In the following sections, we shall eventually establish a criterion, in terms of a binary quadratic operad $\calQ$, for the property $\calO\medcirc\calQ\cong\calO\otimes\calQ$ to hold for every binary quadratic operad $\calO$. In this section, we record the following important observation that we shall use later.

\begin{proposition}\label{prop:ComMagTest}
A binary quadratic operad $\calQ$ satisfies 
 \[
\calO\medcirc\calQ\cong\calO\otimes\calQ 	
 \]
for every binary quadratic operad $\calO$ if and only if $\ComMag\medcirc\calQ\cong\ComMag\otimes\calQ$.
\end{proposition}

\begin{proof}
Let $\calQ=\calT(V)/(R)$. We only need to prove that the condition $\ComMag\medcirc\calQ\cong\ComMag\otimes\calQ$ is sufficient, that is, it implies
 \[
\calO\medcirc\calQ\cong\calO\otimes\calQ 	
 \]
for every binary quadratic operad $\calO$.

As above, we denote by $\mu$ the generator of $\ComMag$. For $b\in \bigotimes_{v\in\mathrm{Vert}(T)}V$, let us denote by $\bar b$ the corresponding element in $\bigotimes_{v\in\mathrm{Vert}(T)}(\k\mu\otimes V)$ arising from the identification $\k\mu\otimes V\cong V$. If $T$ is a binary shuffle tree with $n$ leaves then the composition of maps
\[
(\k\mu\otimes V)^{\otimes (n-1)}
\overset{ \epsilon_T }{\to}
  (\ComMag\medcirc\calQ)(n) \overset{ \cong }{\to} \ComMag(n)\otimes \calQ(n)
\]
sends $\bar b$ to $T\otimes \epsilon_T(b)$.
Hence, Condition \textup{(RComb3)} holds for the operad $\calQ$ since the vector space $\k RC_3\otimes \calQ(3)\subset \ComMag(3)\otimes \calQ(3)$ coincides with $\epsilon_{T_3}((\k\mu\otimes V)^{\otimes 2})=\k RC_3\otimes \epsilon_{T_3}(V^{\otimes 2})$.
Additionally, it follows from the definition of $\medcirc$ that the defining relations of $\ComMag\medcirc \calQ$ are precisely those elements $\bar b\in \calT(\k\mu\otimes V)(3)$ that correspond to shape-homogeneous relations of $\calQ$, i.e., $b\in R\cap D_T$ for some binary shuffle tree $T$ with three leaves.

An arbitrary element $f\in \calT(V)(n)$ can be uniquely represented as a sum of shape-homogeneous components
\[
 f =\sum\limits_T f_T, \quad f_T\in \bigotimes_{v\in\mathrm{Vert}(T)}V,
\]
where the summation is over the set of binary shuffle trees with $n$ leaves.
Therefore, the condition $\ComMag\medcirc\calQ\cong\ComMag\otimes\calQ$ is equivalent to the following property of the ideal $(R)\subset\calT(V)$ of relations of the operad $\calQ$: every shape-homogeneous element from that ideal belongs to the ideal of $\calT(V)$ generated by shape-homogeneous elements from $R$.

For the next step, we shall examine the Manin product $\calO\medcirc\calQ$ for the free operad $\calO=\calT(W)$ generated by an arbitrary $S_2$-module $W$. In order to prove the desired isomorphism, it is enough to show that
if an element $f\in \calT(W\otimes V)(n)$ is a relation of $\calT(W)\otimes \calQ$, then it is a relation of $\calT(W)\medcirc \calQ$. We may write
 \[
f = \sum_{T,e} e_T\otimes b^e_T,
 \]
where $e_T$ ranges over a basis of $\bigotimes_{v\in\mathrm{Vert}(T)}W$, and $b^e_T \in \bigotimes_{v\in\mathrm{Vert}(T)}V$.
By definition, $f$ is a relation of the operad $\calT(W)\otimes \calQ$ if and only if $b^e_T$ belongs to the ideal $(R)$ for every $e$ and $T$.
As mentioned above, all such relations belong to the ideal of $\calT(V)$ generated by shape-homogeneous relations from $R$. On the other hand, the defining relations of $\calT(W)\medcirc\calQ$ are of the form
$s\otimes c$, where $c\in R\cap D_{T_i}$, $s\in \bigotimes_{v\in\mathrm{Vert}(T_i)}W$, $i=1,2,3$.
A certificate of the fact that an element $b$ of $(R)\cap D_T$ can be expressed via operadic compositions involving elements $c\in R\cap D_{T_i}$ can be trivially converted into a certificate of the fact that for every $e\in \bigotimes_{v\in\mathrm{Vert}(T)}W$, the element $e\otimes b\in \calT(W\otimes V)$ can be expressed via operadic compositions involving elements $s\otimes c$ for appropriate decorations $s\in (W^{\otimes 2})_{T_i}$. Hence, every summand of $f$ is a relation of $\calT(W)\medcirc \calQ$.

Finally, suppose $\calO=\calT(W)/(S)$. The kernel of the surjection
 \[
\calT(W)\otimes \calQ\twoheadrightarrow \calO\otimes\calQ
 \]
is the ideal $(S)\otimes \calQ\subseteq\calT(W)\otimes \calQ$.
Since \textup{(RComb3)} holds for $\calQ$, the map $\epsilon_T\colon D_T\to \calQ(n)$ is surjective for every $n$ and every shuffle binary tree $T$ with $n$ leaves.
Hence, a generic element of $S\otimes \calQ(3)\subseteq \calT(W)\otimes \calQ \cong \calT(W)\medcirc \calQ$ may be written as
 \[
\sum\limits_{i=1}^3e_i\otimes b_i\in (\calT(W)\medcirc \calQ)(3),\quad e_i\in \bigotimes_{v\in\mathrm{Vert}(T_i)}W, \quad b_i\in \bigotimes_{v\in\mathrm{Vert}(T_i)}V. 	
 \]
Therefore, the ideal generated by the image of $S\otimes \calQ(3)$ in $\calT(W)\medcirc \calQ$ coincides with the image of
$(S)\otimes \calQ$, thus $\calO\otimes\calQ\cong \calO\medcirc \calQ$.
\end{proof}

\subsection{An associative algebra associated to an operad}\label{sec:A(O)}

Suppose that $\calQ$ is an operad. We can associate to it a graded associative algebra $A(\calQ)$ as follows. We put
 \[
A(\calQ)_n:=\calQ(n+1), 	
 \]
and define the product 
 \[
\calQ(n+1)\otimes\calQ(m+1)=A(\calQ)_n\otimes A(\calQ)_m\to A(\calQ)_{n+m}=\calQ(n+m+1) 	
 \]
as the partial composition map $\circ_{n+1}$. The axioms of an operad imply that this product is associative. If the condition of Proposition \ref{prop:ValletteCond} is satisfied for $\calQ$, the algebra $A(\calQ)$ is generated by its component $A(\calQ)_1$. 

Let us record some instances of this construction.

\begin{proposition}
\leavevmode
\begin{enumerate}
    \item For $\calQ=\Com$, we have $A(\calQ)\cong\k[t]$.
    \item For $\calQ=\AntiCom$, we have $A(\calQ)\cong\k[t]/(t^3)$.
    \item For $\calQ=\Perm$, we have $A(\calQ)\cong\k\langle x,y\rangle/(x^2-xy)$.
 \end{enumerate}
\end{proposition}

\begin{proof}
All of these are obtained by a direct computation. For instance, for the case of $\calQ=\Perm$, the quadratic relations of the algebra $A(\calQ)$ are the relations between shuffle tree monomials whose underlying binary tree is the right comb $RC_3$. For the generators $x$ corresponding to the product $a_1a_2$ and $y$ corresponding to the product $a_2a_1$ of the operad $\Perm$, we have 
\begin{gather*}
\epsilon_{RC_3}(x\otimes x)=a_1a_2a_3,\\
\epsilon_{RC_3}(x\otimes y)=a_1a_3a_2,\\
\epsilon_{RC_3}(y\otimes x)=a_2a_3a_1,\\
\epsilon_{RC_3}(y\otimes y)=a_3a_1a_2,
\end{gather*}
implying that our claim about quadratic relations is correct. It remains to note that already the relation $x^2-xy$ ensures that the dimension of the quotient algebra is $n+1$ in degree $n$, giving the correct dimensions of $A(\Perm)$, so there is no room for further relations.
\end{proof}

Together with Proposition \ref{prop:AntiCom}, this proposition suggests a meaningful necessary condition for the isomorphisms $\calO\medcirc\calQ\cong\calO\otimes\calQ$. 

\begin{lemma}\label{lm:ManinA(Q)}
Suppose that the binary quadratic operad $\calQ$ satisfies $\calO\medcirc\calQ\cong\calO\otimes\calQ$ for all binary quadratic operads $\calO$. Then the associative algebra $A(\calQ)$ is a quadratic algebra.
\end{lemma}

\begin{proof}
Proposition \ref{prop:ComMagTest} suggests to focus on the case $\calO=\ComMag$.  Note that if we consider, for each $n$, the subspace $\k RC_n\otimes \calQ(n)\subset\ComMag(n)\otimes\calQ(n)$, these subspaces form a subalgebra of the algebra $A(\ComMag\otimes\calQ)$ that is isomorphic to $A(\calQ)$. Moreover, the shape-homogeneous splitting of the operad $\ComMag\otimes\calQ$ used in the proof of Proposition \ref{prop:ComMagTest} shows that the relations of that algebra are
 \[
\k T_3\otimes \ker\epsilon_{T_3}=\k RC_3\otimes \ker\epsilon_{RC_3},
 \]
completing the proof. 
\end{proof}

Let us determine a criterion for the property described in this lemma.

It will be useful to introduce some notation. We put $K_T:=\ker\epsilon_T$. As we saw in the proof of Proposition~\ref{prop:ComMagTest}, the (quadratic) relations of $\ComMag\medcirc \calQ$ are precisely the shape-homogeneous relations of $\calQ$: for each three-leaf shuffle tree $T_i$, $i=1,2,3$, these are the elements $\bar c$ for which $c\in K_{T_i}=R\cap D_{T_i}$. The vector space of all arity $n$ consequences of any set of shape-homogeneous relations is shape-homogeneous. For any given binary shuffle tree $T$ with $n$ leaves, the only way a quadratic relation can contribute to the $T$-component of the ideal is by being inserted at an internal edge $e$ of $T$. Formally, an edge $e$ defines an arity-three subtree $S_e$, and we can consider the corresponding space of quadratic relations $K_{S_e}$. The vector space of all consequences of such relations is spanned by elements allowing arbitrary decorations at all remaining vertices; we denote it by $J_{T,e}$. Summing over all internal edges of $T$ gives us the shape-homogeneous $T$-component of the ideal of relations of $\ComMag\medcirc \calQ$, and we define
 \[
J_T:=\sum_e J_{T,e},\qquad Q_T:=D_T/J_T.
 \]
Clearly, we have $J_T\subset K_T$ for every shuffle binary tree $T$. It will be useful to keep in mind the following summary of this paragraph using the notation from the proof of Proposition~\ref{prop:ComMagTest} above: the vector space $J_T$ coincides with the set of all elements $b\in D_T$ such that $\epsilon_T(\bar b)=0$ in $\ComMag\medcirc \calQ$.

The following result concerns $J_{RC_4}$; let us explain in plain words what it is. Shuffle tree monomials
 \[
\rrbincomb{a}{b}{c}{1}{2}{3}{4}	
 \]
of shape $RC_4$ may be identified with the element $a\otimes b\otimes c\in D_{RC_4}$. If $r\in D_{RC_3}$ is a relation that is a combination of three-leaf right combs, we may construct four-leaf right combs relations out of it by forming elements of the form $r\otimes x$ and $x\otimes r$ in $D_{RC_4}$. The first of them corresponds to the edge of $RC_4$ incident to the root, and the second one to the other edge.

\begin{proposition}\label{prop:critA(Q)quad}
Suppose that for the given binary quadratic operad $\calQ$, the map $\epsilon_{RC_3}$ is surjective. The algebra $A(\calQ)$ is quadratic if and only if we have
 \[
\tag{RComb4} K_{RC_4}=J_{RC_4}.
 \]
\end{proposition}

\begin{proof}
If $K_{RC_4}\neq J_{RC_4}$, then the algebra $A(\calQ)$ has cubic relations that do not follow from quadratic ones, so the condition we impose is necessary. Let us prove that it is sufficient, meaning that each $n\ge 4$ we have $K_{RC_n}=J_{RC_n}$, or, equivalently, 
$D_{RC_n}/J_{RC_n}\cong \calQ(n)$. By Proposition \ref{prop:ValletteCond}, surjectivity of $\epsilon_{RC_3}$ shows that right combs span $\calQ(n)$ for all $n\ge 2$; this is accomplished by using local rewriting rules that allow us to rewrite any arity three shuffle tree monomial (corresponding to an edge of a tree) as a linear combination of right comb shuffle tree monomials using, for instance, the so-called graded path-lexicographic ordering of shuffle tree monomials \cite[Ch.~5]{MR3642294}. There are two potential problems that may emerge: these rewriting rules may interact with each other and with quadratic right-comb relations, creating higher degree relations for the algebra $A(\calQ)$. Luckily, both of them can be dealt with using Condition \textup{(RComb4)}, as we shall now see.

First of all, we note that such rewriting does not create new relations by interacting with quadratic right-comb relations. To see that, we note that it can only interact nontrivially with a right comb relation sharing a vertex with it, and in this case the new appearing right comb relations would appear already in arity four, where, by our assumption, they are consequences of quadratic right comb relations. It remains to show that different reduction sequences cannot create new relations. If that happens, two different reduction sequences of the same tree lead to different right comb expressions. Note that reductions on disjoint edges happen in parallel and cannot lead to different expressions. Let us consider two reductions on adjacent edges; these edges together define a subtree of arity four. The resulting right comb expressions of the corresponding element of arity four are two different combinations of right combs that represent the same elements of $\calQ(4)$, so their difference belongs to the kernel of the canonical map from $D_{RC_4}$ to $\calQ(4)$. Condition \textup{(RComb4)} ensures that every element of that kernel is contained in $J_{RC_4}$, so reductions on adjacent edges cannot create any discrepancy either, which establishes the isomorphism $D_{RC_n}/J_{RC_n}\cong \calQ(n)$. 
\end{proof}

It is natural to ask whether the condition of Lemma \ref{lm:ManinA(Q)} is the only obstruction for the isomorphism of the Manin product and the Hadamard product. Let us show that it is not the case.

\begin{proposition}\label{prop:ex-bal}
Let us consider an operad $\calQ$ with one commutative generator $a_1\cdot a_2$ and one anticommutative generator $[a_1,a_2]$ subject to the identities
\begin{gather*}
[[a_1,a_2],a_3]=(a_1\cdot a_2)\cdot a_3=[a_1\cdot a_2,a_3]=0,\\
[a_1,a_2]\cdot a_3=[a_2,a_3]\cdot a_1=[a_3,a_1]\cdot a_2.
\end{gather*}
We have $\dim\calQ(3)=1$ and $\calQ(n)=0$ for $n\ge 4$. Moreover, we have $A(\calQ)\cong\k\langle x,y\rangle/(x^2,xy,y^2)$. Additionally,
the canonical morphism 
 \[
\ComMag\medcirc\calQ\twoheadrightarrow\ComMag\medcirc_{S}\calQ 	
 \]
is not an isomorphism. 
\end{proposition} 

\begin{proof}
Let us denote $x=[a_1,a_2]$ and $y=a_1\cdot a_2$. The space of defining relations $R$ of $\calQ$ is spanned by
\[
\begin{gathered}
 x\vecotimes x,\quad (x\vecotimes x)^{(13)},\quad (x\vecotimes x)^{(23)}, \\
 y\vecotimes y,\quad (y\vecotimes y)^{(13)},\quad (y\vecotimes y)^{(23)}, \\
 x\vecotimes y,\quad (x\vecotimes y)^{(13)},\quad (x\vecotimes y)^{(23)}, \\
 y\vecotimes x + (y\vecotimes x)^{(13)},\quad  y\vecotimes x + (y\vecotimes x)^{(23)}.
 \end{gathered}
\]
In particular, $\dim R=11$, so $\dim \calQ(3)=1$; moreover, the generators $x$, $y$ of the algebra $A(\calQ)$ satisfy the relations $x^2=y^2=xy=0$. By a direct inspection, all monomials of degree 4 in any $\calQ$-algebra are equal to zero, so $\calQ(4)=0$.
 
Finally, we saw in the proof of Proposition \ref{prop:ComMagTest} that the Manin white product with $\ComMag$ only retains the shape-homogeneous relations of $\calQ$, which means that, if we slightly abuse the notation and denote by the same symbols $a_1\cdot a_2$ and $[a_1,a_2]$ the binary operations in $\ComMag\medcirc\calQ$ obtained as tensor products of the generator $\mu$ of $\ComMag$ with the generating operations of $\calQ$, these operations only satisfy the identities
 \[
[[a_1,a_2],a_3] = (a_1\cdot a_2)\cdot a_3 = [a_1\cdot a_2, a_3]=0.
 \]
These identities are not enough to ensure the vanishing of the arity-four component of the operad $\ComMag\medcirc\calQ$: the element $[a_1,a_2]\cdot[a_3,a_4]$ is not equal to zero modulo these relations. Hence, our morphism is not an isomorphism.
\end{proof}

\subsection{A criterion for Hadamard-to-Manin isomorphism}\label{sec:H-M}

In this section, we prove a criterion that ensures, for the given binary quadratic operad $\calQ$, that $\calO\otimes\calQ\cong \calO\medcirc\calQ$ for all binary quadratic operads $\calO$. The example in Proposition \ref{prop:ex-bal} shows that we need to consider the balanced tree
 \[
B_4=\binfork{}{}{}{1}{2}{3}{4}	
 \]
and impose the condition 
 \[
\tag{Bal4} K_{B_4}=J_{B_4}. 
 \]
Let us describe the subspace $J_{B_4}$ precisely. Shuffle tree monomials
 \[
\binfork{b}{a}{c}{1}{2}{3}{4}	
 \]
of shape $B_4$ may be identified with the element $a\otimes b\otimes c\in D_{B_4}$. If $r\in D_{T_1}$ and $r'\in D_{T_3}$ are two relations that are, respectively, combinations of three-leaf left combs of the first type and of three-leaf right combs, we may construct four-leaf balanced tree relations out of them by forming elements $r\otimes x$ and $x\otimes r'$ in $D_{B_4}$. The first of them corresponds to the left edge of $B_4$, and the second one to right one.
\begin{theorem}\label{th:IsoCrit}
Let \(\calQ\) be a binary quadratic operad. The canonical morphism
 \[
\calO\medcirc\calQ
\to
\calO\otimes\calQ 	
 \]
is an isomorphism for every binary quadratic operad $\calO$ if and only if the three-leaf condition \textup{(RComb3)} as well as the four-leaf conditions \textup{(RComb4)} and \textup{(Bal4)} hold. 
\end{theorem}

\begin{proof}
By Proposition \ref{prop:ComMagTest}, it is enough to prove the assertion in the particular case
$\calO=\ComMag$. 

Suppose first that the canonical morphism 
$\calO\medcirc\calQ
\to
\calO\otimes\calQ$ is an isomorphism. This in particular implies that the Hadamard product $\ComMag\otimes\calQ$ is generated by binary operations, so all maps $\epsilon_T$ are surjective, and \textup{(RComb3)} holds. Additionally, Lemma \ref{lm:ManinA(Q)} implies \textup{(RComb4)}.

Under the canonical map $\ComMag\medcirc \calQ \to \ComMag\otimes \calQ$, the element $\bar b\in \bigotimes_{v\in\mathrm{Vert}(T)}(\k\mu\otimes V)$ maps to $T\otimes \epsilon_T(b)\in \ComMag(n)\otimes \calQ(n)$, which vanishes if and only if $b\in K_T$. In particular, for $T=B_4$ we obtain that \textup{(Bal4)} is a necessary condition.

In order to prove that our three conditions are also sufficient for the canonical morphism to be an isomorphism, it is enough to show that \textup{(RComb3)}, \textup{(RComb4)}, and \textup{(Bal4)} imply $J_T=K_T$ for every binary shuffle tree $T$ with $n$ leaves.
Since $J_T\subseteq K_T$ by definition and $D_T/K_T\cong \calQ(n)$ by Proposition~\ref{prop:ValletteCond}, we only need to show the equation
\[
D_T/J_T = D_T/K_T \cong \calQ(n).
\]
By $S_4$-equivariance, it follows from \textup{(RComb4)} and \textup{(Bal4)} that the equation holds for
every tree $T$ with four leaves.
Proposition \ref{prop:critA(Q)quad} implies that this is also true for $T=RC_n$.
The proof of that proposition is reminiscent of the Diamond Lemma \cite{MR506890}, and the same is true for this theorem.
The idea is to transform an arbitrary tree $T$ to the tree of shape $RC_n$ by means of
``local rotations''. The only problem is to trace what happens to the quotient
$D_T/J_T$ under this transformation.

Let us say that two shuffle binary trees $T$ and $T'$ with $n$ leaves are \emph{equivalent modulo a local rotation} (or simply r-equivalent),
if there is an internal edge $e$ in $T$ and an arity three subtree $S'$ of $T'$ so that $T'$ is obtained from $T$ by replacing $S_e$ by $S'$ (and re-grafting the subtrees of leaves of $S_e$ according to their labels). An arbitrary tree $T$ can be transformed to $RC_n$ by a series of local rotations. Hence, it is enough to show that if $T$ and $T'$ are r-equivalent then $D_T/J_T \cong D_{T'}/J_{T'}$.

We know that for all trees $S$ and $S'$ with three leaves we have
 \[
D_S/K_S\cong \calQ(3)\cong D_{S'}/K_{S'}.
 \]
Let us fix an arbitrary lifting of this isomorphism to an isomorphism $\rho\colon D_S\overset{\cong }{\to} D_{S'}$, in a way that we lift the reverse isomorphism to the inverse of the lift. Now, suppose $T'$ is obtained from $T$ by local rotation around an internal edge $e$, so that $S_e=S$ is replaced with $S'$. Then $\rho $ induces the isomorphism $\rho_{e,S'}\colon D_T \overset{\cong }{\to} D_{T'}$.

We only need to show that this is well defined on the quotients, that is, $b\in J_T$ if and only if $\rho_{e,S'}(b)\in J_{T'}$. The latter implication is enough to prove in one direction since local rotation is symmetric: if $T$ and $T'$ are r-equivalent then so are $T'$ and $T$.

Suppose $b\in J_T$. Then $b = \sum\limits_f b_f$, $b_f\in J_{T,f}$, so we may assume $b\in J_{T,f}$ for an internal edge $f$ of the tree $T$, i.e., there exists $c\in K_{S_f}$, such that $b$ is a consequence of $c$.
There are three options for $e$ and $f$:
\begin{itemize}
\item [(a)] $e=f$, in which case
   $\rho_{e,S'}(b)\in J_{T'}$ since it is a consequence of $\rho(c)\in K_{S'}$;
\item [(b)] $e$ and $f$ are disjoint,
   in which case the conclusion $\rho_{e,S'}(b)\in J_{T'}$ is trivial;
\item [(c)] $e$ and $f$ have a common vertex,
   in which case they define an arity-four subtree of $T$ with two internal edges $e$ and $f$.
\end{itemize}
In the latter case, for the arity-four subtree $C$ with the internal edges $e$ and $f$
we already mentioned $K_{C}=J_{C}$ by \textup{(RComb4)} and \textup{(Bal4)}.
Recall that $b\in J_{T,f}$, so, by a slight abuse of notation for tensor product over a finite set, we may write
\[
 b\in J_{C,f} \otimes \bigotimes\limits_{v\notin \mathrm{Vert}(C)} V \subseteq D_C\otimes \bigotimes \limits_{v\notin \mathrm{Vert}(C)} V = D_T,
\]
where $v$ ranges through internal vertices of $T$.
Then
\[
 \rho_{e,S'}(b) \in \rho_{e,S'}(J_{C,f})\otimes \bigotimes\limits_{v\notin \mathrm{Vert}(C')} V\subseteq D_{T'}.
\]
Note that for every $d\in D_C$ we have
$\epsilon_{C'}(\rho_{e,S'}(d))=\epsilon_C(d)\in\calQ(4)$ 
since the lift $\rho $ induces the identity mapping on $\calQ(3)$ via the isomorphisms $D_S/K_S\cong \calQ(3)\cong D_{S'}/K_{S'}$,
so we have $\epsilon_{S'}(\rho(c)) = \epsilon_S(c)$ for all $c\in D_S$.
Therefore, $\rho_{e,S'}(J_{C,f})\subseteq K_{C'}=J_{C'}$.
Finally,
\[
 \rho_{e,S'}(b) \in J_{C'}\otimes \bigotimes\limits_{v\notin \mathrm{Vert}(C')} V \subseteq J_{T'},
\]
as desired.

In all three cases (a)--(c) we obtain a well-defined mapping $D_T/J_T\to D_{T'}/J_{T'}$, and the same can be done in the reverse direction, proving that we have an isomorphism.
\end{proof}

\section{Classification of ``Hadamard\texorpdfstring{$=$}{}Manin'' operads with one binary generator}\label{sec:classif}

In what follows, we classify operads with one binary operation satisfying the criterion of Theorem \ref{th:IsoCrit}. For a binary operation possessing some symmetry type (commutativity or anti-commutativity), examining Examples \ref{exmp:com} and \ref{exmp:anti} together with Proposition \ref{prop:AntiCom} instantly shows that in addition to operads where all compositions of non-unit elements vanish, only the operad $\Com$ satisfies that criterion. Thus, we may work with the free symmetric operad $\calT(V)$, where $V$ is the regular $S_2$-module; we use the polarisation trick \cite{MR2225770}, and choose a basis of $V$ consisting of a commutative binary operation $a\cdot b$ and an anticommutative binary operation $[a,b]$. The four right-comb monomials in $\calT(V)(3)$ are
$a\cdot(b\cdot c)$, $[a,b\cdot c]$, $a\cdot[b,c]$, and $[a,[b,c]]$.

The component $\calT(V)(3)$ has dimension $12$ and decomposes, as an $S_3$-module, as
 \[
\calT(V)(3)\cong
V(2,1)^{\oplus 4}\oplus \triv^{\oplus 2}\oplus \sgn^{\oplus 2}.
 \]
A choice of a relation space $R\subseteq\calT(V)(3)$ of representation type
$V(2,1)^{\oplus r}\oplus\triv^{\oplus t}\oplus\sgn^{\oplus s}$
is therefore parametrized by the product of Grassmannians
 \[
\Gr(r,4)\times\Gr(t,2)\times\Gr(s,2). 	
 \]
For the four copies of $V(2,1)$ we choose the following bases $(E_i^{(1)},E_i^{(2)})$, $1\le i\le 4$, which transform in the same way under $S_3$: 
\begin{align*}
E_1^{(1)}
 &= [a,b]\cdot c-a\cdot[b,c],
&
E_1^{(2)}
 &= [a,c]\cdot b+a\cdot[b,c],
\\[1mm]
E_2^{(1)}
 &= [[a,b],c]+[a,[b,c]],
&
E_2^{(2)}
 &= [[a,c],b]-[a,[b,c]],
\\[1mm]
E_3^{(1)}
 &= -[a\cdot b,c]+2[a\cdot c,b]+[a,b\cdot c],
&
E_3^{(2)}
 &= 2[a\cdot b,c]-[a\cdot c,b]+[a,b\cdot c],
\\[1mm]
E_4^{(1)}
 &= (a\cdot b)\cdot c-2(a\cdot c)\cdot b+a\cdot(b\cdot c),
&
E_4^{(2)}
 &= -2(a\cdot b)\cdot c+(a\cdot c)\cdot b+a\cdot(b\cdot c).
\end{align*}
For the two copies of the trivial module, we take
\begin{gather*}
T_1=[a,b\cdot c]-[a\cdot b,c]-[a\cdot c,b],\\ T_2=a\cdot(b\cdot c)+(a\cdot b)\cdot c+(a\cdot c)\cdot b,
\end{gather*}
and for the two copies of the sign module,
\begin{gather*}
S_1=[a,[b,c]]-[[a,b],c]+[[a,c],b],\\
S_2=a\cdot[b,c]+[a,b]\cdot c-[a,c]\cdot b.
\end{gather*}
Thus the multiplicity space for the standard summands has ordered basis
$(E_1,E_2,E_3,E_4)$,
while those for the trivial and sign summands have ordered bases
$(T_1,T_2)$, and $(S_1,S_2)$.
All projective and Grassmannian coordinates below refer to these choices.

A $3$-plane $U$ in $\k^4$ corresponding to a choice of three copies of $V(2,1)$ is encoded by the dual projective
coordinates $[h_0:h_1:h_2:h_3]\in\PP^3$ which are just the coefficients of the equation of $U$.
For a line in the trivial or sign multiplicity space we write respectively
$[y_0:y_1]\in\PP^1$ and $\qquad [z_0:z_1]\in\PP^1$.
For a $2$-plane in $\k^4$ we use the Pl\"ucker coordinates
$[p_{01}:p_{02}:p_{03}:p_{12}:p_{13}:p_{23}]$ satisfying the usual Pl\"ucker relation
 \[
p_{01}p_{23}-p_{02}p_{13}+p_{03}p_{12}=0. 	
 \]

If we have a relation space $R\subset\calT(V)(3)$ of representation type
$V(2,1)^{\oplus r}\oplus\triv^{\oplus t}\oplus\sgn^{\oplus s}$, 
and we know that the three-leaf condition \textup{(RComb3)} holds, the dimension of $R$ is at least $8$. This dimension count does not yet guarantee that the three-leaf condition holds, but it gives a useful constraint for the cases we should consider: it is necessary that $2r+s+t\ge 8$, giving us sixteen possibilities. For each of them, a \texttt{Python}/\texttt{SymPy} program parametrizes
the quadratic relations on all Schubert cells of the corresponding parameter space. The condition \textup{(RComb3)} allowing to rewrite all left-comb monomials as combinations of right-comb monomials is equivalent to the
projection of $R$ onto the space spanned by the eight left-comb monomials having rank $8$. \texttt{Python}/\texttt{SymPy} computes the corresponding minors and selects finitely many principal open subsets covering the locus where \textup{(RComb3)} holds.

On each of these open subsets, \texttt{Python}/\texttt{SymPy} uses an invertible minor to express the eight left-comb monomials in terms of
right-comb monomials. The remaining relations give a space $K$ of right-comb relations. The program then constructs three matrices
describing, respectively, the quadratic right-comb consequences of $K$, the additional right-comb relations arising from
overlapping rewriting rules and contextual consequences of $K$, and the quadratic relations supported on the balanced four-leaf
tree. The condition \textup{(RComb4)} is equivalent to the second matrix not increasing the rank of the first; once \textup{(RComb4)} holds,
the condition \textup{(Bal4)} is equivalent to equality of the ranks of the first and third matrices.

The resulting polynomial matrices are passed to \texttt{Magma} \cite{MR1484478}, which independently verifies the completeness
of the chosen open cover and determines, by exact ideal computations and exhaustive stratification according to matrix ranks, where
the two four-leaf conditions hold. In particular, the computation includes all exceptional loci where ranks drop. Finally,
\texttt{Magma} verifies that the resulting constructible sets coincide with those stated in the following classification table whose columns present the arities three and four conditions of Theorem \ref{th:IsoCrit} (thus, to apply the criterion, one must take the intersection). For the sake of completeness, we would like to remind the reader of the standard notation $V(f_1,\ldots,f_k)$ for the set of common zeros of $f_1,\ldots,f_k$, and $D(f)$ for the standard open set $\{f\ne 0\}$. 
The programs, generated inputs, and verification logs are available at
\url{https://github.com/vladimirdotsenko/ManinProductConditions}.

\begin{center}
\small
\begin{longtable}{c>{\raggedright\arraybackslash}p{1.6cm}>{\raggedright\arraybackslash}p{5.6cm}>{\raggedright\arraybackslash}p{5cm}}
\toprule
$(r,t,s)$ & parameters & (RComb3) & (RComb4) \& (Bal4)\\
\midrule
\endhead
(4,0,0)& point & point & empty\\
(3,2,0)& $\PP^3$ & empty & ---\\
(3,0,2)& $\PP^3$ & empty & ---\\
(3,1,1)& $\PP^3\times\PP^1\times\PP^1$ &
$D((h_2y_0+h_3y_1)(h_0z_1-h_1z_0))$ &
empty\\
(4,1,0)& $\PP^1$ & all $\PP^1$ & empty\\
(4,0,1)& $\PP^1$ & all $\PP^1$ & empty\\
(3,2,1)& $\PP^3\times\PP^1$\ &
$\big((\PP^3\setminus V(h_2,h_3))\times\PP^1\big)
 \cap D(h_0z_1-h_1z_0)$ &
empty\\
(3,1,2)& $\PP^3\times\PP^1$\ &
$\big((\PP^3\setminus V(h_0,h_1))\times\PP^1\big)
 \cap D(h_2y_0+h_3y_1)$ &
$V(y_1,h_2-3h_0,h_0^2-h_1h_3)$\\
(4,2,0)& point & point & empty\\
(4,1,1)& $\PP^1\times\PP^1$ & all $\PP^1\times\PP^1$ &
$D(y_0z_0z_1(y_1^2z_0^2-y_0^2z_1^2))$\\
(4,0,2)& point & point & empty\\
(3,2,2)& $\PP^3$ &
$\PP^3\setminus(V(h_0,h_1)\cup V(h_2,h_3))$ &
$D(h_0h_1h_2h_3(h_0^2h_2^2-h_1^2h_3^2))$\\
(4,2,1) & $\PP^1$& all $\PP^1$ & $D(z_0z_1)$\\
(4,1,2) & $\PP^1$& all $\PP^1$ & $D(y_0)$\\
(4,2,2)& point & point & point\\
(2,2,2) & $\Gr(2,4)$& $D(p_{01}p_{23})\subset\Gr(2,4)$ & empty\\
\bottomrule
\end{longtable}
\end{center}

Let us describe the resulting operads directly, classifying them up to isomorphism. Note that the automorphism group of $\calT(V)$ is $\k^\times\times\k^\times$, since every automorphism must rescale each of generators $a\cdot b$ and $[a,b]$. The diagonal subgroup $\Delta(\k^\times)$ stabilizes the subspace $R\subseteq\calT(V)(3)$, and hence the group acting on quotients of $\calT(V)$ is $\k^\times\times\k^\times/\Delta(\k^\times)\cong\k^\times$.

In the case $(3,1,2)$, all operads of this type are isomorphic to the operad $\Perm$. 

In the case $(3,2,2)$, we normalize $h_3=-1$ and write $[u:v:s:-1]=[h_0:h_1:h_2:h_3]$, with the four-leaf constraints becoming
$uvs(u^2s^2-v^2)\neq0$. 
Under the action of the automorphism group, the triple $(u,v,s)$ is replaced by the triple $(tu,t^2v,ts)$. Thus, for orbit representatives we may set $s=1$, with arbitrary $(u,v)\in\k^\times\times\k^\times$ satisfying $u^2\neq v^2$. 

The identities defining this operad are
\begin{gather*}
(a\cdot b)\cdot c
 =
 -\frac12a\cdot(b\cdot c)
 -\frac{1}{2v}[a,[b,c]],\qquad
[a\cdot b,c]
 =
 -\frac32\,a\cdot(b\cdot c)
 -[a,b\cdot c]
 -\frac{1}{2v}[a,[b,c]],\\
[[a,b],c]
 =
 -\frac32v\,a\cdot(b\cdot c)
 +\frac12[a,[b,c]],\qquad
[a,b]\cdot c
 =
 -\frac32u\,a\cdot(b\cdot c)
 +a\cdot[b,c]
 +\frac{3u}{2v}[a,[b,c]],\\
(a\cdot c)\cdot b
 =
 -\frac12a\cdot(b\cdot c)
 +\frac{1}{2v}[a,[b,c]],\qquad 
[a\cdot c,b]
 =
 -\frac32\,a\cdot(b\cdot c)
 -[a,b\cdot c]
 +\frac{1}{2v}[a,[b,c]],\\
[[a,c],b]
 =
 -\frac32v\,a\cdot(b\cdot c)
 -\frac12[a,[b,c]],\qquad
[a,c]\cdot b
 =
 -\frac32u\,a\cdot(b\cdot c)
 -a\cdot[b,c]
 -\frac{3u}{2v}[a,[b,c]],
\end{gather*}
together with
\begin{gather*}
[a,b\cdot c]+a\cdot(b\cdot c)=0,\\ 
a\cdot[b,c]+\frac uv[a,[b,c]]=0.
\end{gather*}
A direct computation shows that this operad vanishes from arity four onwards for any $(u,v)$.

In the cases $(4,1,1)$, $(4,2,1)$, and $(4,1,2)$, our operads have eight common identities expressing left combs in terms of right combs; interestingly enough, those identities do not depend on the parameters, they are
\begin{gather*}
(a\cdot b)\cdot c=a\cdot(b\cdot c),\qquad 
[a\cdot b,c]=-[a,b\cdot c],\\
[a,b]\cdot c=a\cdot[b,c],\qquad 
[[a,b],c]=-[a,[b,c]],\\
(a\cdot c)\cdot b=a\cdot(b\cdot c),\qquad 
[a\cdot c,b]=-[a,b\cdot c],\\
[a,c]\cdot b=-a\cdot[b,c],\qquad 
[[a,c],b]=[a,[b,c]].
\end{gather*}

In the case $(4,1,1)$, the two additional identities are
\begin{equation*}
[a,b\cdot c]+y\,a\cdot(b\cdot c)=0,\qquad
[a,[b,c]]+z\,a\cdot[b,c]=0.
\end{equation*}
Under the action of the automorphism group, the elements $y$ and $z$ are simultaneously rescaled, so for orbit representatives we may set $z=1$, with arbitrary $y\in\k\setminus\{-1,1\}$. A direct computation shows that this operad vanishes from arity four onwards for $y\neq 0$ and has a one-dimensional component in all arities starting from four for $y=0$.

In the case $(4,2,1)$, the three additional identities are
\begin{gather*}
a\cdot(b\cdot c)=0,\qquad
[a,b\cdot c]=0,\qquad
[a,[b,c]]+z\,a\cdot[b,c]=0.
\end{gather*}
Under the action of the automorphism group, the parameter $z$ is rescaled, so we have one orbit, corresponding to $z=1$. A direct computation shows that this operad vanishes from arity four onwards.

In the case $(4,1,2)$, the three additional identities are
\begin{gather*}
[a,b\cdot c]+y\,a\cdot(b\cdot c)=0,\\
a\cdot[b,c]=0,\qquad
[a,[b,c]]=0.
\end{gather*}
Under the action of the automorphism group, the parameter $y$ is rescaled, so we have two orbits, corresponding to $y=0$ and to $y=1$ respectively. A direct computation shows that this operad vanishes from arity four onwards for $y=1$ and has a one-dimensional component in all arities starting from four for $y=0$.

In the case $(4,2,2)$, we have the trivial operad whose components vanish from arity three onwards. 

In particular, among the operads satisfying our constraints whose generator has no symmetry, there are, up to isomorphism, just three operads that are not nilpotent. They are
\begin{itemize}
\item the operad $\Perm$ in case $(3,1,2)$,
\item the operad corresponding to the parameter $y=0$ in the case $(4,1,2)$, which is the operad of associative algebras for which the identity 
 \[
 a_1a_2a_3=a_{\sigma(1)}a_{\sigma(2)}a_{\sigma(3)}	
 \]
holds for all $\sigma\in S_3$, 
\item the operad corresponding to the parameter $y=0$ in the case $(4,1,1)$, which is isomorphic to the operad with one binary operation $a_1,a_2\mapsto a_1a_2$ satisfying the identities
\begin{gather*}
[a_1,a_2]a_3=[a_2,a_3]a_1,\\
[a_1a_2+a_2a_1,a_3]=0,\\
a_1(a_2a_3)=a_2(a_3a_1),\\
a_1[a_2,a_3]=0,
\end{gather*}
which does not seem to have been studied before. This operad has the same Poincaré series as the operad from \cite[Prop.~3.6]{MR4576938}, but the argument for non-Koszulness given there is not applicable; in fact, we do not know whether this operad is Koszul. 
\end{itemize}
Since Koszul duality exchanges Manin white products with Manin black products, it is reasonable to mention the Koszul dual operads of the three operads listed above. The first Koszul dual is the operad of pre-Lie algebras, the second Koszul dual is the operad of Lie-admissible algebras, and the third Koszul dual describes Lie admissible algebras for which the identity $x^2x=0$ holds.  

It would be interesting to see if, for different choices of $S_2$-module of generators, we still have finitely many non-nilpotent isomorphism classes of operads satisfying the criterion of Theorem~\ref{th:IsoCrit}. 

\printbibliography

\end{document}